\documentclass[11pt,a4paper]{amsart}

\usepackage[T1]{fontenc}
\usepackage{lmodern}
\usepackage{amsmath,amssymb,amsthm,mathtools}
\usepackage[margin=1.1in]{geometry}
\usepackage{tikz}
\usepackage[hidelinks]{hyperref}
\usepackage{float}

\numberwithin{equation}{section}

\newtheorem{theorem}{Theorem}[section]
\newtheorem{proposition}[theorem]{Proposition}
\newtheorem{lemma}[theorem]{Lemma}
\newtheorem{corollary}[theorem]{Corollary}

\theoremstyle{remark}
\newtheorem{remark}[theorem]{Remark}

\renewcommand{\Re}{\operatorname{Re}}
\renewcommand{\Im}{\operatorname{Im}}

\newcommand{\C}{\mathbb C}
\newcommand{\R}{\mathbb R}
\newcommand{\Pb}{\mathbb P}
\newcommand{\PbR}{\mathbb P^{\mathbb R}}
\newcommand{\E}{\mathbb E}
\newcommand{\ind}{\mathbf 1}
\newcommand{\supp}{\operatorname{supp}}
\newcommand{\sn}{\mathsf s}
\newcommand{\cs}{\mathsf c}
\newcommand{\av}[1]{\langle #1\rangle}

\title[Elliptic ensembles: half-plane and index constraints]
{Elliptic Ginibre ensembles under half-plane and index constraints}

\author{Mohamed Bouali}
\address{Institut Pr\'eparatoire aux \'Etudes d'Ing\'enieurs\\Universit\'e de Tunis\\ Universit\'e de Tunis El Manar}
\email{bouali25@laposte.net}


\begin{document}
\begin{abstract}
We study the elliptic Ginibre ensemble conditioned to have all its eigenvalues
in a half-plane $\{\Re z\le a\}$. For every ellipticity $\rho\in(-1,1)$ and
every $a$ we determine the equilibrium measure and the large deviation rate
explicitly. In the intermediate regime the measure has a planar part of
constant density and a singular part on the wall, and the rate has two
transitions of order $7/2$. We also prove large deviations when at most $cN$
eigenvalues, $c<\frac12$, lie in the right half-plane, and we show that the
limiting measure carries mass exactly $c$ there. For a rank-one perturbation of
the matrix we compute the correction of order $N$ to the probability of
confinement. Finally, we treat real elliptic matrices, with applications to the
stability of large random systems, and describe the crossover to the Hermitian
case as $\rho\to1$.
\end{abstract}

\maketitle

\section{Introduction}

\subsection{Setting}
For $\rho\in(-1,1)$ and $z=x+iy$ put
\[
 p=1+\rho,\qquad q=1-\rho,\qquad Q(z)=\frac{x^2}{p}+\frac{y^2}{q}.
\]
Let $z_1,\dots,z_N$ be the eigenvalues of
\[
 X=\sqrt{p/2}\,H+i\sqrt{q/2}\,K,
\]
where $H,K$ are independent GUE matrices with density proportional to
$\exp(-\frac N2\operatorname{tr}H^2)$. Their joint law $\Pb_N$ has density
$Z_N^{-1}e^{-\mathcal H_N}$ with respect to area measure on $\C^N$, where
\[
 \mathcal H_N=N\sum_jQ(z_j)-\sum_{j\ne k}\log|z_j-z_k| .
\]
At speed $N^2$, the empirical measure $\mu_N=N^{-1}\sum_j\delta_{z_j}$ is
governed by
\[
 I(\mu)=\iint\Bigl[\frac{Q(z)+Q(w)}2-\log|z-w|\Bigr]d\mu(z)\,d\mu(w).
\]
Without constraints, $I$ is minimised by the uniform measure on the ellipse
$E_\rho=\{x^2/p^2+y^2/q^2\le1\}$, and $\min I=\frac34$.

We ask how this picture changes when eigenvalues are pushed out of a
half-plane. Such questions arise in the study of the stability of large random
linear systems \cite{May} and of the index of random energy landscapes
\cite{BFK}. For $a\in\R$ let $\mu_a$ minimise $I$ over probability measures
supported on $\{\Re z\le a\}$, and put $\mathcal F(a)=I(\mu_a)-\frac34$.

\subsection{The equilibrium measure}
\begin{figure}[ht]
\centering
\includegraphics[width=0.6\textwidth]{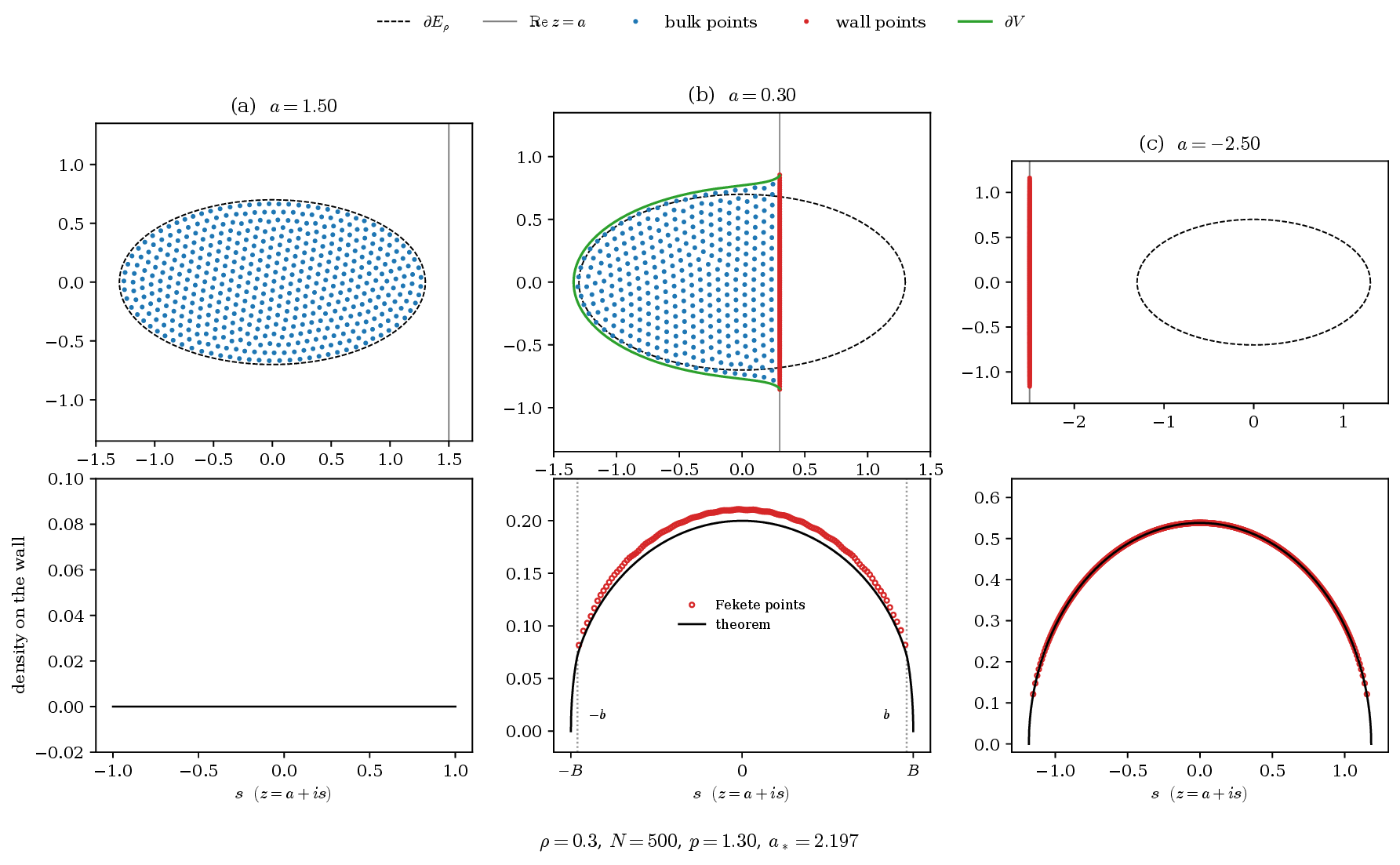}
\caption{Numerical minimisers of $\mathcal H_N$ under the constraint
$\Re z_j\le a$, for $\rho=0.3$ and $N=500$; from left to right
$a=1.5,\ 0.3,\ -2.50$. Top: the points, the boundary of $E_\rho$ (dashed), the
wall and, in the middle, the boundary of $V$. Bottom: the density of points on
the wall, estimated from the gaps between neighbours (circles), and the
limiting density (line). In the middle column the wall carries a fraction
$0.300$ of the points, against a limiting mass $0.285$; this finite-size
discrepancy decreases as $N$ grows.}
\label{fig:fekete}
\end{figure}

There are three regimes, separated by $a=p$, the right edge of the ellipse,
and $a=-a_*$, where $a_*=p\sqrt{2/q}$. For $a\ge p$ the constraint has no
effect. For $-a_*<a<p$ a planar domain of constant density coexists with a
singular measure on the wall. For $a\le-a_*$ the whole mass lies on the wall
(Figure~\ref{fig:fekete}).

The intermediate regime is described by one parameter $\alpha\in(0,\pi)$. Put
$\delta=\pi q/p$, $\cs=\cos\alpha$, $\sn=\sin\alpha$ and $\eta=\alpha+\delta$,
and define $r>0$ and $a$ by
\begin{equation}\label{eq:ra}
 r^2=\frac{\pi q}{p\,(\eta-\sn\cs)},\qquad
 a=\frac{rp}{q}\Bigl[2\cs-\frac p\pi\bigl((\pi-\alpha)\cs+\sn\bigr)\Bigr].
\end{equation}
By Lemma~\ref{lem:par}, $\alpha\mapsto a$ is a decreasing bijection from
$(0,\pi)$ onto $(-a_*,p)$. The shape of the support is given by
\[
 L(\theta)=\log\left|\frac{\sin\frac{\alpha+\theta}2}
 {\sin\frac{\alpha-\theta}2}\right|,\qquad
 y(\theta)=\frac{rp}\pi\bigl[\eta\sin\theta+(\cos\theta-\cs)L(\theta)\bigr],
\]
with $y(\pm\alpha)$ defined by continuity. Let $b=y(\alpha)=rp\eta\,\sn/\pi$,
let $V$ be the domain bounded by the segment $[a-ib,a+ib]$ and the curve
\[
 a+rp(\cos\theta-\cs)+iy(\theta),\qquad\alpha\le\theta\le2\pi-\alpha,
\]
and let $B=y(\theta_*)$ be the maximum of $y$ on $(0,\alpha)$, which is unique
and exceeds $b$ (Lemma~\ref{lem:ya}). For $0\le s\le B$ let
$\theta_1(s)\in[0,\theta_*]$ solve $y(\theta_1)=s$. For $b\le s\le B$ let
$\theta_2(s)\in[\theta_*,\alpha]$ solve $y(\theta_2)=s$, and put
$\theta_2(s)=\alpha$ for $0\le s<b$.

\begin{theorem}\label{thm:measure}
Let $\rho\in(-1,1)$.
\begin{enumerate}
\item[(a)] If $a\ge p$, then $\mu_a$ is the uniform measure on $E_\rho$.
\item[(b)] If $-a_*<a<p$, then
\[
 d\mu_a=\frac{\ind_V\,dA}{\pi pq}+g_a(s)\,ds\Big|_{z=a+is},\qquad
 g_a(s)=\frac r{\pi q}\bigl[\cos\theta_1(|s|)-\cos\theta_2(|s|)\bigr],
\]
where $g_a$ is supported on $[-B,B]$.
\item[(c)] If $a\le-a_*$, then $\mu_a$ is the semicircle law on
$\{a+is:|s|\le\sqrt{2q}\}$.
\end{enumerate}
In case (b) the density $g_a$ is continuous, $g_a(\pm B)=0$, and $g_a$ is not
real-analytic at $\pm b$; in particular it is not a semicircle density.
\end{theorem}

\subsection{Large deviations and transitions}

\begin{theorem}\label{thm:rate}
For every $a\in\R$,
\[
 \lim_{N\to\infty}\frac1{N^2}\log\Pb_N\bigl(\max_j\Re z_j\le a\bigr)
 =-\mathcal F(a),
\]
where $\mathcal F(a)=0$ for $a\ge p$,
$\mathcal F(a)=\frac{a^2}p-\frac12\log\frac q2$ for $a\le-a_*$, and for
$-a_*<a<p$,
\begin{equation}\label{eq:Fa}
 \mathcal F(a)=-\log r+\frac{2a}p\Bigl(\frac ap-r\cos\alpha\Bigr)
 +\frac{a\,r^3\sin^3\alpha}{3\pi q}.
\end{equation}
\end{theorem}

\begin{theorem}\label{thm:trans}
$\mathcal F\in C^3(\R)\setminus C^4(\R)$. For $-a_*<a<p$, with
$m_1=\int z\,d\mu_a$,
\[
 \mathcal F'(a)=\frac{2m_1}p<0,\qquad
 \mathcal F''(a)=\frac4{p^2}\,
 \frac{\alpha-\sin\alpha\cos\alpha}{\alpha-\sin\alpha\cos\alpha+\delta}.
\]
Moreover,
\begin{align*}
 \mathcal F(a)&\sim\frac{2^{13/2}}{105\pi\,q\,p^{5/2}}\,(p-a)^{7/2},
 &&a\uparrow p,\\
 \frac{a^2}p-\frac12\log\frac q2-\mathcal F(a)&\sim
 \frac{2^{15/4}q^{7/4}}{105\pi\,p^{5/2}}\,(a+a_*)^{7/2},
 &&a\downarrow-a_*.
\end{align*}
\end{theorem}

\begin{corollary}[The wall through the centre]\label{cor:centre}
For $a=0$, $\alpha\in(0,\pi/2)$ solves $\tan\alpha-\alpha=\delta$, and
\[
 \Pb_N(\text{all }\Re z_j\le0)=r^{N^2(1+o(1))},\qquad
 r^2=\frac{\pi q}{p\,\sin^2\!\alpha\,\tan\alpha}.
\]
\end{corollary}

Since $Q(-z)=Q(z)$, these results also describe confinement to right
half-planes. Moreover, $iX$ is an elliptic Ginibre matrix with $\rho$ replaced
by $-\rho$, so they cover the half-planes $\{\Im z\le a\}$ and $\{\Im z\ge a\}$
as well.

\subsection{Prescribed index}
The \emph{index} of $X$ is the number of its eigenvalues in the right
half-plane. Typically it is close to $N/2$. We condition it to be at most
$cN$, where $0\le c<\frac12$, and let
\[
 \mathcal A_c=\{\mu:\ \mu(\{\Re z>0\})\le c\}.
\]

\begin{theorem}\label{thm:indexintro}
Let $\rho\in(-1,1)$ and $0\le c<\frac12$. The functional $I$ has a unique
minimiser $\mu_{\rho,c}$ on $\mathcal A_c$, and:
\begin{enumerate}
\item[(a)] the constraint is saturated,
$\mu_{\rho,c}(\{\Re z>0\})=c$;
\item[(b)] as $N\to\infty$,
\[
 \frac1{N^2}\log\Pb_N\bigl(\#\{j:\Re z_j>0\}\le cN\bigr)
 \longrightarrow-\bigl(I(\mu_{\rho,c})-\tfrac34\bigr)<0;
\]
\item[(c)] conditionally on this event, $\mu_N$ concentrates on
$\mu_{\rho,c}$;
\item[(d)] for $c=0$, $\mu_{\rho,0}$ is the measure $\mu_0$ of
Theorem~\ref{thm:measure} with $a=0$, and the limit in (b) equals $\log r$,
with $r$ as in Corollary~\ref{cor:centre}.
\end{enumerate}
\end{theorem}
\begin{figure}[H]
    \centering
    \includegraphics[width=0.6\textwidth]{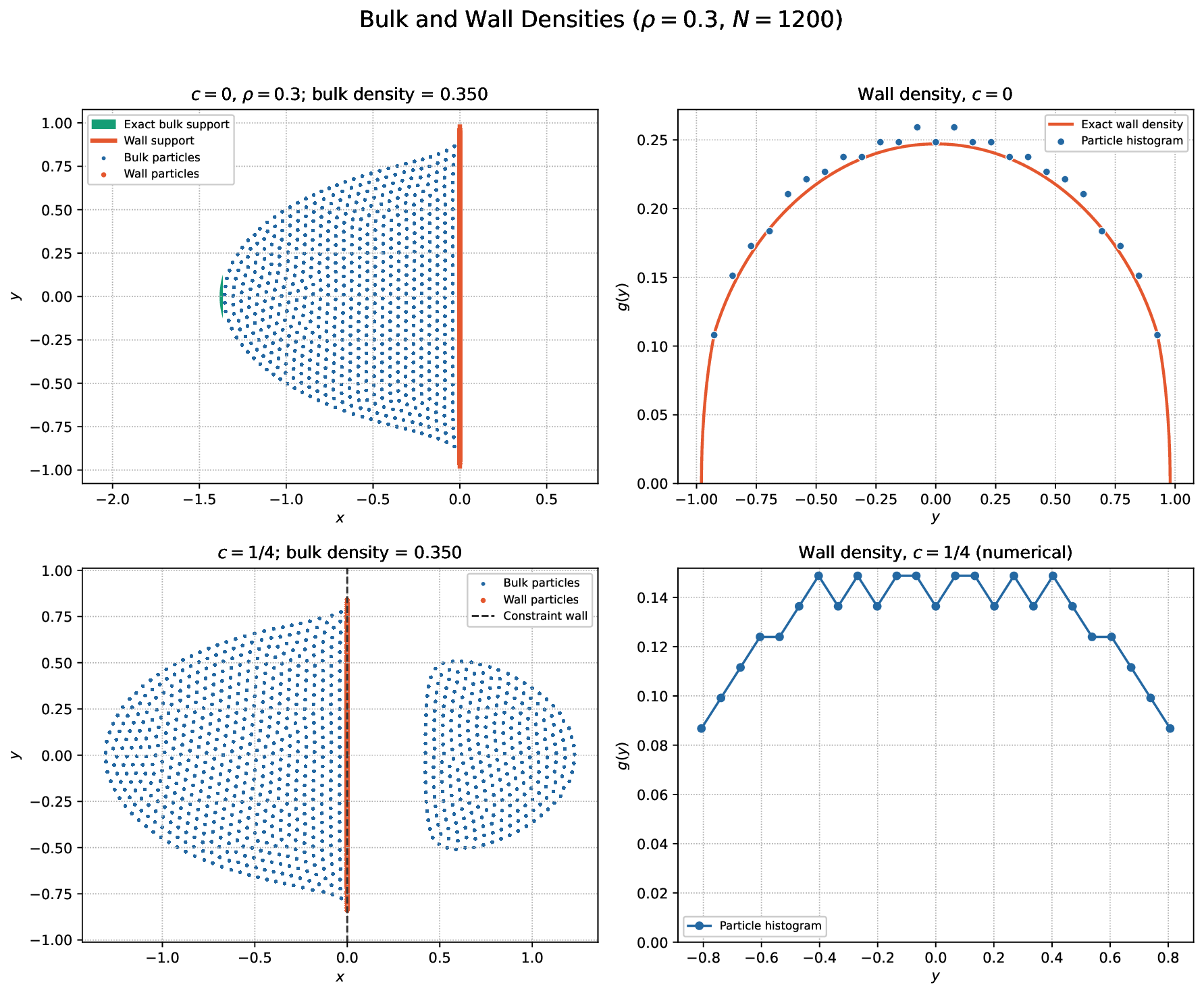}
    \caption{Numerical configurations with $N=1200$ and $\rho=0.3$, for the
    index constraint $\#\{j:\Re z_j>0\}\le cN$. Top row: $c=0$, which is the
    case $a=0$ of Theorem~\ref{thm:measure}. The points fill the planar domain
    $V$, of density $1/(\pi pq)\approx0.350$, and accumulate on the imaginary
    axis; on the right, the histogram of the wall points is compared with the
    exact density $g_0$. Bottom row: $c=1/4$, where no explicit formula is
    available. The planar part appears to split into two components, one on
    each side of the imaginary axis, and only the left one touches the
    singular part; on the right, the histogram of the wall points, whose
    oscillations are due to binning.}
    \label{fig:index}
\end{figure}
\begin{proof}
Existence, uniqueness, (b) and (c) are proved in Section~\ref{sec:ldp}
(Theorem~\ref{thm:index}), and (d) follows from
Theorems~\ref{thm:measure} and \ref{thm:rate}. For (a), let
$\mu=\mu_{\rho,c}$ and let $\nu$ be the uniform measure on $E_\rho$, so that
$\nu(\{\Re z>0\})=\frac12$. Since $\nu\notin\mathcal A_c$, we have
$I(\mu)>I(\nu)$. If $\mu(\{\Re z>0\})<c$, then
$\mu_t=(1-t)\mu+t\nu$ belongs to $\mathcal A_c$ for small $t>0$, and
$I(\mu_t)\le(1-t)I(\mu)+tI(\nu)<I(\mu)$, a contradiction.
\end{proof}

For $0<c<\frac12$ we do not have an explicit formula for $\mu_{\rho,c}$; this
is left open.

\subsection{Rank-one perturbations}
We next ask how a deterministic perturbation of rank one affects confinement.
Let $u\in\C^N$ be a unit vector and let $\Pb^\theta_N$ be the law of
$X+\theta uu^*$ and of its eigenvalues. If $\theta=o(\sqrt N)$, the large
deviations at speed $N^2$ are unchanged (Theorem~\ref{thm:stable}). A fixed
perturbation is visible at order $N$. For $\theta\ge0$, let
\[
 F_N=\{\Re z_j\le0\text{ for all }j\},\qquad\kappa=\frac{2\theta}p,
\]
and let $\lambda\in(0,1]$ be the unique solution of
\[
 \int\frac{d\mu_0(z)}{\lambda-\kappa\Re z}=1 .
\]

\begin{theorem}\label{thm:rankintro}
For every $\rho\in(-1,1)$ and $\theta\ge0$,
\[
 \lim_{N\to\infty}\frac1N\log\frac{\Pb^\theta_N(F_N)}{\Pb_N(F_N)}
 =\Phi(\theta):=\lambda-1-\frac{\theta^2}2
 -\int\log(\lambda-\kappa\Re z)\,d\mu_0(z).
\]
Moreover, $\Phi(0)=0$, $\Phi(\theta)\le-\theta^2/2$, and as $\theta\to\infty$,
\[
 \Phi(\theta)=-\frac{\theta^2}2-(1-m_w)\log\theta+O(1),
\]
where $m_w=\mu_0(i\R)>0$ is the mass on the wall.
\end{theorem}

The theorem follows from Theorem~\ref{thm:wall} and Corollary~\ref{cor:Phi}.
The starting point is an exact formula for the likelihood ratio
(Proposition~\ref{prop:exact}). Because $\mu_0$ charges the wall, $\Phi$ has no
transition for $\theta\ge0$. This contrasts with the unconstrained ensemble,
where an outlier appears for $\theta>1$.

\subsection{Real matrices and stability}
Let $X^{\R}$ be the real elliptic matrix, with centred Gaussian entries such
that $\E X_{jk}^2=1/N$ and $\E X_{jk}X_{kj}=\rho/N$ for $j\ne k$, and
$\E X_{jj}^2=(1+\rho)/N$. The same measures $\mu_a$ and $\mu_{\rho,c}$ govern
this ensemble, with half the rate (Theorem~\ref{thm:realwall}). In particular,
\[
 \lim_{N\to\infty}\frac1{N^2}\log
 \Pb\bigl(\text{all eigenvalues of }X^{\R}\text{ satisfy }\Re z\le a\bigr)
 =-\tfrac12\mathcal F(a).
\]
This is the probability that the system $\dot v=(X^{\R}-a)v$ is stable, up to
the boundary case.

\subsection{The crossover to one dimension}
Section~\ref{sec:cross} treats $\rho=\rho_N\to1$, at an arbitrary speed. The
rate converges to the one-dimensional one, and the limits $N\to\infty$ and
$\rho\to1$ commute. In particular, $-\log r\to\frac12\log3$ at $a=0$, the
Dean--Majumdar exponent \cite{DM}. Near the edge, the behaviour
$(p-a)^{7/2}$ turns into $(2-a)^3$ through an explicit scaling function on the
scale $p-a\asymp q^2$ (Theorem~\ref{thm:window}).

\subsection{Related work}
For $\rho=0$ and general constraint regions, Armstrong, Serfaty and Zeitouni
\cite{ASZ} showed that the minimiser consists of a constant-density planar part
and a singular part on the boundary of the region; for half-planes they
identified when the measure is purely singular. Confinement to half-spaces in
higher dimensions and for Riesz interactions is studied in
\cite{BFMS,FIT,BLY}. For $\rho=0$ and an arbitrary wall position, explicit
formulas for the measure and the rate were obtained very recently by Byun
\cite{Byun}, who also points to the elliptic ensemble and the crossover to one
dimension as natural extensions. For $\rho=0$,
Theorems~\ref{thm:measure}, \ref{thm:rate} and \ref{thm:trans} recover results
of \cite{Byun} after the reflection $z\mapsto-z$. Our method is different:
\cite{Byun} obtains the hard wall as a limit of soft potentials, while we use
an explicit conformal map and verify the Euler--Lagrange conditions directly.
The scaling, mean value and translation arguments of
Section~\ref{sec:ratefn} also appear in \cite{Byun}.

See also \cite{Kar} for a thin-obstacle formulation, \cite{MNSV,DM} for
one-dimensional analogues, and \cite{BLO} for upper tails of extremal
eigenvalues of elliptic Ginibre matrices. For real elliptic matrices with
$0\le\rho<1$, Ben Arous, Fyodorov and Khoruzhenko \cite{BFK} obtained a large
deviation principle for the empirical measure and used it to count equilibria;
the minimisers under half-plane constraints were not determined explicitly
there for $0<\rho<1$.

\subsection{ Organisation}
In the intermediate regime the function $(\bar z-\rho z)/(pq)$, which equals
the Cauchy transform of $\mu_a$ on the planar part, has to be continued to the
exterior of the support. The reflection structure of the boundary conditions
leads to the explicit conformal map \eqref{eq:phi} of the exterior of the unit
disc onto the exterior of the support. The Euler--Lagrange inequality then
follows from monotonicity of the effective potential, first in the vertical
direction and then along the real axis. The rate follows from a scaling
identity and a mean value property. For real matrices, conjugate pairs of
eigenvalues carry the complex weight up to the inequality
$\mathrm{erfc}(t)\le e^{-t^2}$, which gives half of the complex functional. For
the rank-one perturbation we average over the Schur decomposition, and for the
crossover we rescale the imaginary parts by $\sqrt{q/N}$.

Section~\ref{sec:var} contains variational preliminaries and
Section~\ref{sec:ldp} the large deviation estimates.
Theorem~\ref{thm:measure} is proved in Section~\ref{sec:measure}, and
Theorems~\ref{thm:rate} and \ref{thm:trans} in Section~\ref{sec:ratefn}.
Section~\ref{sec:real} treats real matrices, Section~\ref{sec:cross} the
crossover $\rho\to1$ and Section~\ref{sec:rankone} rank-one perturbations.
\section{Variational preliminaries}\label{sec:var}

For a probability measure $\mu$ with compact support and finite energy put
$U^\mu(z)=\int\log|z-w|\,d\mu(w)$, $W_\mu=Q-2U^\mu$ and
$C_\mu(z)=\int d\mu(w)/(z-w)=2\partial_zU^\mu$. Then, in the sense of
distributions,
\begin{equation}\label{eq:dW}
 \partial_zW_\mu=\partial_zQ-C_\mu,\qquad
 \partial_zQ=\frac{\bar z-\rho z}{pq},\qquad\partial_{\bar z}C_\mu=\pi\mu .
\end{equation}
Write $\mathcal E(\sigma)=-\iint\log|z-w|\,d\sigma(z)\,d\sigma(w)$. For a
neutral signed measure $\sigma$ with compact support and finite energy,
$\mathcal E(\sigma)\ge0$, with equality only if $\sigma=0$ \cite{ST}. If
$\mu,\nu$ are probability measures of this kind, then
\begin{equation}\label{eq:expand}
 I\bigl((1-t)\mu+t\nu\bigr)=I(\mu)+t\int W_\mu\,d(\nu-\mu)
 +t^2\mathcal E(\nu-\mu).
\end{equation}
Hence $I$ is strictly convex. Its sublevel sets are compact
(Lemma~\ref{lem:upper}, whose proof is independent of this section), so $I$
has a unique minimiser on each of the closed convex sets $\mathcal A_c$ and
$\{\mu:\supp\mu\subset\{\Re z\le a\}\}$.

\begin{lemma}\label{lem:suff}
Let $\mu$ be supported on $\{\Re z\le a\}$, with compact support and finite
energy, such that $W_\mu\ge\ell$ on $\{\Re z\le a\}$ and $W_\mu=\ell$ on
$\supp\mu$. Then $\mu=\mu_a$.
\end{lemma}

\begin{proof}
Let $\nu$ be admissible with finite energy. Since $W_\mu\to\infty$ at infinity
and by \eqref{eq:expand} with $t=1$ (approximating $\nu$ by its normalised
restrictions to large discs),
\[
 I(\nu)-I(\mu)=\int W_\mu\,d(\nu-\mu)+\mathcal E(\nu-\mu)
 \ge\ell-\ell=0.\qedhere
\]
\end{proof}

\section{Large deviations}\label{sec:ldp}

For measurable $A\subset\C^N$ set $Z_N(A)=\int_Ae^{-\mathcal H_N}dA^N$, and
for $F\subset\mathcal P(\C)$ set $Z_N(F)=Z_N(\{\mu_N\in F\})$. Principles of
the type proved here are classical for Coulomb gases; see \cite{BAZ,PH}. We
include short proofs because the same lemmas give the conditioned events.

\begin{lemma}\label{lem:upper}
$I$ has compact sublevel sets, and for every closed $F\subset\mathcal P(\C)$
\[
 \limsup_{N\to\infty}N^{-2}\log Z_N(F)\le-\inf_FI .
\]
\end{lemma}

\begin{proof}
Since $p,q<2$ we have $Q(z)\ge|z|^2/2$, and $|z-w|\le(1+|z|)(1+|w|)$. Hence
$f(z,w)\ge h(z)+h(w)$ with $h(z)=|z|^2/4-\log(1+|z|)$. Let $C_0\ge0$ be such
that $h\ge-C_0$. Put $f_M=\min(f,M)$ and
$J_M(\mu)=\iint f_M\,d\mu\,d\mu$. Then $f_M$ is bounded and continuous, so
$J_M$ is weakly continuous, and $I=\sup_MJ_M$ by monotone convergence.
Consequently $I$ is lower semicontinuous. Choose $R_M$ with $h\ge M+C_0$
outside the disc of radius $R_M$. Then $f_M=M$ if $|z|>R_M$, so
\begin{equation}\label{eq:tight}
 J_M(\mu)\ge M\,\mu(\{|z|>R_M\})-2C_0,
\end{equation}
which shows that sublevel sets of $I$ are tight, hence compact.

Next, $\mathcal H_N=\sum_{j\ne k}f(z_j,z_k)+\sum_jQ(z_j)$, and since
$f_M=M$ on the diagonal,
$\sum_{j\ne k}f_M(z_j,z_k)=N^2J_M(\mu_N)-NM$. Therefore
\[
 Z_N(F)\le\Bigl(\int e^{-Q}dA\Bigr)^N\exp\bigl(-N^2\inf_FJ_M+NM\bigr).
\]
It remains to show that $m:=\lim_{M\to\infty}\inf_FJ_M\ge\inf_FI$. If
$m<\infty$, take $\mu_M\in F$ with $J_M(\mu_M)\le\inf_FJ_M+1/M$. For
$M\ge M'$ we have $J_{M'}(\mu_M)\le J_M(\mu_M)\le m+1/M$, so $(\mu_M)$ is
tight by \eqref{eq:tight}. A limit point $\mu\in F$ satisfies
$J_{M'}(\mu)\le m$ for all $M'$, hence $I(\mu)\le m$.
\end{proof}

\begin{lemma}\label{lem:sample}
Let $\nu$ be a compactly supported probability measure with bounded density
$\omega$, and let $A_N\subset\C^N$ satisfy
$p_N=\nu^{\otimes N}(A_N)\to1$. Then
$\liminf N^{-2}\log Z_N(A_N)\ge-I(\nu)$.
\end{lemma}

\begin{proof}
Let $z_j$ be independent with law $\nu$, and put
$V_N=\mathcal H_N+\sum_j\log\omega(z_j)$. Restricting the integral to the set
where all $\omega(z_j)>0$ and using Jensen's inequality,
\[
 Z_N(A_N)\ge\E\bigl[\ind_{A_N}e^{-V_N}\bigr]
 \ge p_N\exp\bigl(-\E[V_N\ind_{A_N}]/p_N\bigr).
\]
Now $\E\mathcal H_N=N^2I(\nu)+N\iint\log|z-w|\,d\nu\,d\nu$ and
$\E\bigl|\sum_j\log\omega(z_j)\bigr|\le N\int\omega|\log\omega|\,dA=O(N)$.
On the support, $\mathcal H_N\ge-CN^2$, because $Q\ge0$ and $\log|z_j-z_k|$
is bounded above. Hence
\[
 \E[V_N\ind_{A_N}]\le N^2I(\nu)+CN^2(1-p_N)+O(N),
\]
and the claim follows.
\end{proof}

\begin{lemma}\label{lem:reg}
Let $\mu$ be compactly supported with finite energy, and $\mu^{(\epsilon)}$
its convolution with the uniform measure on the disc of radius $\epsilon$.
Then $\mu^{(\epsilon)}$ has a bounded density,
$\mu^{(\epsilon)}\to\mu$ weakly, and
$\limsup_{\epsilon\to0}I(\mu^{(\epsilon)})\le I(\mu)$.
\end{lemma}

\begin{proof}
The first two claims are clear. Since $-\log|\cdot|$ is superharmonic, its
average over a disc is at most its value at the centre. Applying this once in
each variable shows that $\mathcal E(\mu^{(\epsilon)})\le\mathcal E(\mu)$.
Finally $\int Q\,d\mu^{(\epsilon)}\to\int Q\,d\mu$.
\end{proof}

\begin{theorem}\label{thm:ldp}
Under $\Pb_N$ the measures $\mu_N$ satisfy a large deviation principle at
speed $N^2$ with good rate function $I-\frac34$.
\end{theorem}

\begin{proof}
Let $O$ be open and $\mu\in O$ with $I(\mu)<\infty$, and let $\epsilon>0$. The
normalised restrictions of $\mu$ to large discs have energies tending to
$I(\mu)$ by dominated convergence. Lemma~\ref{lem:reg} then gives $\nu\in O$
as in Lemma~\ref{lem:sample} with $I(\nu)\le I(\mu)+\epsilon$. By the law of
large numbers $\nu^{\otimes N}(\mu_N\in O)\to1$, so Lemma~\ref{lem:sample}
gives $\liminf N^{-2}\log Z_N(O)\ge-\inf_OI$. Together with
Lemma~\ref{lem:upper} this yields $N^{-2}\log Z_N\to-\min I$ and the large
deviation principle. Finally, for the uniform measure on $E_\rho$ one has
$\int Q=\frac12$, and the logarithmic energy of the uniform measure on an
ellipse with semi-axes $e_1,e_2$ is $\frac14-\log\frac{e_1+e_2}2$ \cite{ST},
which equals $\frac14$ here. So $\min I=\frac34$.
\end{proof}

\begin{theorem}\label{thm:index}
For $0\le c<\frac12$,
\[
 \lim_{N\to\infty}\frac1{N^2}\log\Pb_N(\#\{j:\Re z_j>0\}\le cN)
 =-\bigl(I(\mu_{\rho,c})-\tfrac34\bigr),
\]
and for $a\in\R$,
\[
 \lim_{N\to\infty}\frac1{N^2}\log\Pb_N(\max_j\Re z_j\le a)=-\mathcal F(a).
\]
In both cases, conditionally on the event, the probability that $\mu_N$ lies
outside a given neighbourhood of the minimiser is at most $e^{-\sigma N^2}$
for some $\sigma>0$ and all large $N$.
\end{theorem}

\begin{proof}
Both events have the form $\{\mu_N\in F\}$ with $F$ closed, so the upper
bounds follow from Lemma~\ref{lem:upper} and $N^{-2}\log Z_N\to-\frac34$.

\emph{Lower bound for the wall.} The measure $\mu_a$ has compact support
(Theorem~\ref{thm:measure}, proved in Section~\ref{sec:measure} without use of
this theorem). Translate it by $-2\epsilon$ and apply Lemma~\ref{lem:reg}.
The result is supported in $\{\Re z\le a-\epsilon\}$ and its energy is at most
$I(\mu_a)+o(1)$. Apply Lemma~\ref{lem:sample} with $p_N=1$.

\emph{Lower bound for the index.} Let $\mu=\mu_{\rho,c}$. It has compact
support: otherwise, moving the mass far from the origin to a compact set in the
same half-plane would lower $I$. Translate its
restriction to $\{\Re z\le0\}$ by $-2\epsilon$ and its restriction to
$\{\Re z>0\}$ by $+2\epsilon$. No distance between two points of the support
decreases, so $\mathcal E$ does not increase, while $\int Q$ changes by
$o(1)$. Apply Lemma~\ref{lem:reg} to obtain $\nu_\epsilon$, supported in
$\{|\Re z|\ge\epsilon\}$, with mass at most $c$ on the right. If $c=0$, apply
Lemma~\ref{lem:sample} with $p_N=1$. If $c>0$, replace $\nu_\epsilon$ by
$(1-t)\nu_\epsilon+t\nu_0$, where $\nu_0$ is uniform on $\{|z+2|<1\}$. Its
mass on the right is less than $c$, so $p_N\to1$ by the law of large numbers,
and its energy is at most $(1-t)I(\nu_\epsilon)+tI(\nu_0)$
(by convexity of $I$). Let $\epsilon$ and then $t$ tend to $0$.

\emph{Concentration.} Apply Lemma~\ref{lem:upper} to $F$ minus an open
neighbourhood of the minimiser. By compactness of sublevel sets and
uniqueness, the infimum of $I$ there is strictly larger than $\min_FI$.
\end{proof}

\begin{remark}
We do not determine $\mu_{\rho,c}$ for $0<c<\frac12$. For $\rho=0$ the
structure of such minimisers is covered by the regularity theory of
\cite{ASZ}; we expect the same for all $\rho$, with a part of constant density
and a part on the imaginary axis.
\end{remark}

\section{The equilibrium measure}\label{sec:measure}

We prove Theorem~\ref{thm:measure}. Case (a) is clear, since
$E_\rho\subset\{\Re z\le a\}$ for $a\ge p$.

\subsection{The pure wall}
Let $a\le-a_*$, $R=\sqrt{2q}$, and let $\mu$ be the semicircle law in (c),
with density $\frac2{\pi R^2}\sqrt{R^2-s^2}$. For $\zeta=z-a$ off the segment
$[-iR,iR]$,
\[
 C_\mu(z)=\frac2{R^2}\bigl(\sqrt{\zeta^2+R^2}-\zeta\bigr),
\]
with $\sqrt{\zeta^2+R^2}\sim\zeta$ at infinity. By \eqref{eq:dW},
$\partial_yW_\mu=2y/q+2\Im C_\mu$. On the segment $\Im C_\mu=-y/q$ from both
sides, so $W_\mu=\ell$ is constant there. On the line, for $s>R$,
\[
 \partial_yW_\mu(a+is)=\frac2q\sqrt{s^2-R^2}>0,
\]
and $W_\mu(a-is)=W_\mu(a+is)$. Hence $W_\mu\ge\ell$ on the whole line. Write
$\zeta=\frac R2(\tau-\tau^{-1})$ with $|\tau|\ge1$; then
$C_\mu=2/(R\tau)$, so $|C_\mu|\le2/R$. Therefore, for $x<a$,
\[
 \partial_xW_\mu=2\Bigl(\frac xp-\Re C_\mu\Bigr)
 \le2\Bigl(\frac ap+\frac2R\Bigr)\le0,
\]
since $a\le-a_*=-2p/R$. Thus $W_\mu\ge\ell$ on the half-plane, and
Lemma~\ref{lem:suff} applies.

\subsection{The parameters}
From now on $-a_*<a<p$.

\begin{lemma}\label{lem:par}
$\alpha\mapsto a(\alpha)$ is a decreasing bijection from $(0,\pi)$ onto
$(-a_*,p)$, and
\begin{equation}\label{eq:da}
 r'=-\frac{r\,\sn^2}{\eta-\sn\cs},\qquad
 a'=-\frac{p^2r\,\sn\,(\eta^2-\sn^2)}{\pi q\,(\eta-\sn\cs)} ,
\end{equation}
where $'$ is the derivative in $\alpha$.
\end{lemma}

\begin{proof}
Note that $\eta>\alpha\ge\sn$, so $\eta-\sn\cs>0$. Since $r^2(\eta-\sn\cs)$ is
constant and $(\eta-\sn\cs)'=1-\cos2\alpha=2\sn^2$, we get the formula for
$r'$. As $p\eta=2\pi-p(\pi-\alpha)$, the second equation in \eqref{eq:ra} can
be written
\[
 a=\frac{rp^2}{\pi q}\,(\eta\cs-\sn).
\]
Since $(\eta\cs-\sn)'=-\eta\sn$,
\[
 a'=-\frac{rp^2\sn}{\pi q(\eta-\sn\cs)}
 \bigl[\sn(\eta\cs-\sn)+\eta(\eta-\sn\cs)\bigr],
\]
and the bracket equals $\eta^2-\sn^2$. As $\alpha\to0$, $r\to1$ and $a\to p$;
as $\alpha\to\pi$, $r^2\to q/2$ and $a\to-a_*$.
\end{proof}

\begin{lemma}\label{lem:ya}
On $(0,\alpha)$, the function $y$ is strictly increasing and then
strictly decreasing, with a unique maximum at some
$\theta_*\in(0,\alpha)$. Moreover,
\[
    y''(\theta_*)\ne0,
    \qquad
    y(\theta_*)>b.
\]
On $(\alpha,\pi)$, one has $y(\theta)>0$.
\end{lemma}

\begin{proof}
Differentiating the expression
\[
 y(\theta)=\frac{rp}{\pi}
 \left[(\cos\theta-\cs)L(\theta)+\eta\sin\theta\right]
\]
and using
\[
 L'(\theta)=\frac{\sn}{\cos\theta-\cs},
\]
we obtain
\[
 y'(\theta)=-\frac{rp}{\pi}k(\theta)\sin\theta,
\]
where
\[
 k(\theta)=L(\theta)
       -\frac{\sn+\eta\cos\theta}{\sin\theta}.
\]
A direct differentiation gives
\[
 k'(\theta)=
 \frac{(\eta-\sn\cs)\cos\theta+\sn-\eta\cs}
 {\sin^2\theta\,(\cos\theta-\cs)}.
\]

For $\theta\in(0,\alpha)$, we have $\cos\theta>\cs$.
Since $\eta-\sn\cs>0$, the numerator is increasing as a
function of $\cos\theta$. At $\cos\theta=\cs$, it equals
\[
 (\eta-\sn\cs)\cs+\sn-\eta\cs
 =\sn(1-\cs^2)=\sn^3>0.
\]
Hence $k'(\theta)>0$ throughout $(0,\alpha)$.

Furthermore,
\[
 \lim_{\theta\downarrow0}k(\theta)=-\infty,
 \qquad
 \lim_{\theta\uparrow\alpha}k(\theta)=+\infty.
\]
Thus $k$ has a unique zero $\theta_*\in(0,\alpha)$.
The sign of $y'$ now shows that $y$ is strictly increasing
on $(0,\theta_*)$ and strictly decreasing on
$(\theta_*,\alpha)$. In particular, $\theta_*$ is its unique
maximum.

Differentiating the expression for $y'$ and using
$k(\theta_*)=0$, we find
\[
 y''(\theta_*)=
 -\frac{rp}{\pi}k'(\theta_*)\sin\theta_*<0.
\]
Thus $y''(\theta_*)\ne0$.

Since $y$ is continuous at $\alpha$ and
$y(\alpha)=b$, the strict maximum gives
\[
 y(\theta_*)>y(\alpha)=b.
\]

It remains to establish positivity on $(\alpha,\pi)$.
For $\theta\in(\alpha,\pi)$, put
\[
 v=\frac{\tan(\alpha/2)}{\tan(\theta/2)}.
\]
Then $0<v<1$. Using the identities
\[
 L(\theta)=2\operatorname{artanh}v,
 \qquad
 \frac{\cs-\cos\theta}{\sin\theta}
 =\frac{\sn(1-v^2)}{2v},
\]
together with
\[
 \operatorname{artanh}v\leq\frac{v}{1-v^2},
\]
gives
\[
 y(\theta)\geq
 \frac{rp}{\pi}(\eta-\sn)\sin\theta>0,
\]
provided $\eta>\sn$. This proves the lemma.
\end{proof}

\subsection{The conformal map}
Put $u=1/\zeta$, $P(\zeta)=\frac12(\zeta+\zeta^{-1})-\cs$, and for
$|\zeta|>1$
\begin{align}
 X(\zeta)&=\frac{\pi-\alpha}\pi+\frac1{\pi i}
 \bigl[\log(1-e^{i\alpha}u)-\log(1-e^{-i\alpha}u)\bigr]\notag\\
 &=\frac{\pi-\alpha}\pi-\frac2\pi\sum_{n\ge1}\frac{\sin n\alpha}n\,u^n,
 \label{eq:Xseries}\\
 \phi(\zeta)&=a+rp\Bigl[P(\zeta)X(\zeta)
 +\frac\eta{2\pi}(\zeta-\zeta^{-1})\Bigr].\label{eq:phi}
\end{align}
Differentiating \eqref{eq:Xseries} gives
\begin{equation}\label{eq:Xprime}
 X'(\zeta)=\frac{\sn}{\pi\,\zeta\,P(\zeta)} .
\end{equation}

\begin{lemma}\label{lem:bdry}
The function $\phi$ extends continuously to $|\zeta|=1$, and
\[
 \phi(e^{i\theta})=
 \begin{cases}
 a+iy(\theta),&|\theta|\le\alpha,\\[2mm]
 a+rp(\cos\theta-\cs)+iy(\theta),
       &\alpha\le\theta\le2\pi-\alpha.
 \end{cases}
\]
\end{lemma}

\begin{proof}
For $0<\psi<2\pi$, we use
\[
 \log(1-e^{i\psi})
 =
 \log\left(2\sin\frac{\psi}{2}\right)
 +i\frac{\psi-\pi}{2}.
\]
The boundary values below are understood as radial limits
from $|\zeta|>1$.

For $-\alpha<\theta<\alpha$, applying this identity with
\[
 \psi_1=\alpha-\theta,\qquad
 \psi_2=2\pi-\alpha-\theta
\]
gives
\[
 X(e^{i\theta})=\frac{i}{\pi}L(\theta),
\]
where
\[
 L(\theta)=
 \log\frac{\sin((\alpha-\theta)/2)}
               {\sin((\alpha+\theta)/2)}.
\]
For $\alpha<\theta<2\pi-\alpha$, applying the identity with
\[
 \psi_1=2\pi+\alpha-\theta,\qquad
 \psi_2=2\pi-\alpha-\theta
\]
gives
\[
 X(e^{i\theta})=1+\frac{i}{\pi}L(\theta),
\]
where in this interval
\[
 L(\theta)=
 \log\frac{\sin((2\pi+\alpha-\theta)/2)}
               {\sin((2\pi-\alpha-\theta)/2)}.
\]

Since
\[
 P(e^{i\theta})=\cos\theta-\cs,
 \qquad
 e^{i\theta}-e^{-i\theta}=2i\sin\theta,
\]
substitution into \eqref{eq:phi} yields
\[
 \phi(e^{i\theta})
 =a+rp\left[
 (\cos\theta-\cs)X(e^{i\theta})
 +\frac{i\eta}{\pi}\sin\theta
 \right].
\]
The asserted formulas follow by separating real and imaginary
parts, with $y$ given by
\[
 y(\theta)=\frac{rp}{\pi}
 \left[
 (\cos\theta-\cs)L(\theta)+\eta\sin\theta
 \right],
\]
where the appropriate expression for $L$ is used on each
interval.

We finally check continuity at the endpoints. As
$\theta\to\alpha$, the logarithmic factor satisfies
\[
 L(\theta)=O\!\left(1+
       |\log|\theta-\alpha||\right),
\]
and
\[
 \cos\theta-\cs=O(|\theta-\alpha|).
\]
Consequently,
\[
 (\cos\theta-\cs)L(\theta)\longrightarrow0
 \qquad(\theta\to\alpha).
\]
The same argument applies as $\theta\to2\pi-\alpha$.
Thus the product $P(e^{i\theta})X(e^{i\theta})$ has a
continuous extension at both endpoints, with value zero.
The remaining term in \eqref{eq:phi} is manifestly continuous.
Therefore $\phi$ extends continuously to the unit circle,
and the stated boundary parametrization holds.
\end{proof}

\begin{lemma}\label{lem:coef}
$\phi(\zeta)=r\zeta+d_0+d_1u+d_2u^2+O(u^3)$ with
\[
 d_0=\frac{2a}p-2r\cs,\qquad d_1=r-\frac qr,\qquad
 d_2=-\frac{2pr\sn^3}{3\pi}.
\]
\end{lemma}

\begin{proof}
Put $x_0=(\pi-\alpha)/\pi$ and $\chi_n=2\sin n\alpha/(\pi n)$. By
\eqref{eq:Xseries},
\begin{align*}
PX={}&\frac{x_0}2\zeta-\Bigl(\cs x_0+\frac{\chi_1}2\Bigr)+\Bigl(\frac{x_0}2+\cs\chi_1-\frac{\chi_2}2\Bigr)u\\
&+\Bigl(-\frac{\chi_1}2+\cs\chi_2-\frac{\chi_3}2\Bigr)u^2+O(u^3).
\end{align*}
The coefficient of $\zeta$ in $\phi$ is
$rp\,(x_0/2+\eta/(2\pi))=rp(\pi+\delta)/(2\pi)=r$. The constant term is
$a-rp(\cs x_0+\sn/\pi)$, which equals $2a/p-2r\cs$ by \eqref{eq:ra}. Since
$\cs\chi_1-\chi_2/2=\sn\cs/\pi$ and $x_0/2-\eta/(2\pi)=x_0-1/p$,
\[
 d_1=rp\Bigl(x_0+\frac{\sn\cs}\pi-\frac1p\Bigr).
\]
By the first equation in \eqref{eq:ra},
$p(\pi-\alpha+\sn\cs)=2\pi-\pi q/r^2$, which gives $d_1=r-q/r$. The formula
for $d_2$ follows from $\sin3\alpha=3\sn-4\sn^3$.
\end{proof}

Put $K=\overline V\cup[a-iB,a+iB]$.

\begin{lemma}\label{lem:map}
$\phi$ is a conformal bijection of $\{|\zeta|>1\}$ onto
$\mathbb C\setminus K$, and
\[
   \Im\phi(\zeta)>0
   \qquad\text{if }|\zeta|>1\text{ and }\Im\zeta>0.
\]
\end{lemma}

\begin{proof}
Put
\[
   \gamma(\theta)=\phi(e^{i\theta}),\qquad
   0\leq\theta\leq 2\pi.
\]
By Lemmas~\ref{lem:ya} and~\ref{lem:bdry}, the part of $\gamma$
corresponding to $\alpha\leq\theta\leq2\pi-\alpha$ traverses the
simple arc $\Gamma$ from $a+ib$ to $a-ib$, through the region
$\{\Re z<a\}$. The simplicity of this arc follows from the
strict monotonicity of $\Re\phi(e^{i\theta})$ on each of its two
halves. The remaining part, corresponding to
$-\alpha\leq\theta\leq\alpha$ (with the parameter understood
modulo $2\pi$), lies on the line $\Re z=a$ and traverses the
segments from $a-ib$ to $a-iB$, then to $a+iB$, and then to
$a+ib$. Thus each antenna
\[
   \{a+is:b<|s|\leq B\}
\]
is traversed twice, once in each direction.

In particular, $\gamma$ is a closed, possibly self-overlapping,
oriented curve. Its winding number is understood in the usual
sense
\[
   \operatorname{wind}(\gamma,w)
   =\frac{1}{2\pi i}\int_\gamma\frac{dz}{z-w},
   \qquad w\notin\gamma.
\]
The oppositely oriented antenna traversals cancel. The remaining
simple-arc geometry, with the orientation specified above, gives
\[
   \operatorname{wind}(\gamma,w)=
   \begin{cases}
      1,&w\in V,\\
      0,&w\in\mathbb C\setminus K.
   \end{cases}                                                    \tag{1}
\]
Here the boundary points of $K$ are excluded from the
winding-number assertion.

For $w\notin\gamma$, let $n(w)$ denote the number of solutions of
$\phi(\zeta)=w$ in $|\zeta|>1$, counted with multiplicity. Apply
the argument principle to the annulus
\[
    1+\varepsilon<|\zeta|<R.
\]
For $R$ sufficiently large, the image of the outer circle has
winding number one about $w$, since $\phi(\zeta)\sim r\zeta$
at infinity. The positively parametrized inner circle contributes
with the opposite sign to the positively oriented boundary of
the annulus. Consequently, for sufficiently small $\varepsilon$,
\[
 n(w)=1-\operatorname{wind}
 \bigl(\theta\mapsto\phi((1+\varepsilon)e^{i\theta}),w\bigr).
\]
The boundary extension of $\phi$ is continuous, and $w\notin\gamma$.
Hence the curves
$\theta\mapsto\phi((1+\varepsilon)e^{i\theta})$
converge uniformly to $\gamma$ as $\varepsilon\downarrow0$.
Their winding numbers about $w$ therefore agree with that of
$\gamma$ for all sufficiently small $\varepsilon$. It follows
from (1) that
\[
       n(w)=1-\operatorname{wind}(\gamma,w),
\]
and consequently
\[
       n(w)=0\quad(w\in V),\qquad
       n(w)=1\quad(w\in\mathbb C\setminus K).                    \tag{2}
\]

We next show that $\phi$ does not take a value in $K$ at any
point of the open exterior disc. Suppose, to the contrary, that
\[
       \phi(\zeta_0)=w_0\in K,\qquad |\zeta_0|>1.
\]
If $w_0\in\overline V$, the open mapping theorem implies that
the image of every neighbourhood of $\zeta_0$ contains a
neighbourhood of $w_0$. Such an image therefore intersects $V$.
This gives a point of $V$ with a preimage in the open exterior
disc, contradicting $n=0$ on $V$ in (2).

It remains to consider a point on an antenna. By conjugation
symmetry, it is enough to consider
\[
       w_0=a+is,\qquad b<s\leq B.
\]

First suppose that $b<s<B$. Choose
$\theta_1<\theta_*<\theta_2$ such that
\[
       y(\theta_1)=y(\theta_2)=s,\qquad
       y'(\theta_1)>0>y'(\theta_2),
\]
where $y(\theta)=\Im\phi(e^{i\theta})$ and $\theta_*$
is the maximum point on the upper antenna. By the hypotheses
in Lemmas~\ref{lem:ya} and~\ref{lem:bdry}, the boundary map
is locally conformal at $e^{i\theta_j}$; in particular,
$\phi'(e^{i\theta_j})\ne0$. The tangent and outward radial
directions of the image of the unit circle are respectively
\[
   i e^{i\theta_j}\phi'(e^{i\theta_j})
   \quad\text{and}\quad
   e^{i\theta_j}\phi'(e^{i\theta_j}).
\]
Moreover,
\[
 \Re\!\left(e^{i\theta_j}\phi'(e^{i\theta_j})\right)
   =\frac{d}{d\theta}\Im\phi(e^{i\theta})
      \bigg|_{\theta=\theta_j}
   =y'(\theta_j).
\]
Thus the images of the exterior half-neighbourhoods of
$e^{i\theta_1}$ and $e^{i\theta_2}$ lie locally on opposite
sides of the line $\Re z=a$. Since the boundary images pass
through $w_0$, these two half-neighbourhoods together provide
preimages, arbitrarily close to the unit circle, of points on
both sides of the wall near $w_0$.

The local inverse theorem at $\zeta_0$ implies that a full
neighbourhood of $w_0$ is contained in the image of a
neighbourhood of $\zeta_0$. Choose a point $w$ sufficiently
close to $w_0$, off the wall, and on the side for which the
boundary construction also gives a preimage near the unit
circle. The two preimages are distinct, contradicting
$n(w)=1$ in (2).

Now suppose that $s=B$. Let $\zeta_*=e^{i\theta_*}$, so that
\[
       \phi(\zeta_*)=a+iB,\qquad
       \phi'(\zeta_*)=0,\qquad
       \phi''(\zeta_*)\ne0.
\]
The last two properties are part of the endpoint
nondegeneracy hypothesis supplied by Lemma~\ref{lem:ya}
(or must be established there). Factoring the double zero
and taking a local analytic square root, we obtain a conformal
coordinate $\tau$ near $\zeta_*$, with $\tau(\zeta_*)=0$,
such that
\[
       \phi(\zeta)=a+iB+\tau(\zeta)^2.                            \tag{3}
\]
For $\zeta=e^{i\theta}$ near $\zeta_*$, the boundary image lies
on the line $\Re z=a$ and below $a+iB$. It follows from (3)
that $\tau(e^{i\theta})^2$ is real and nonpositive.
Consequently, the boundary arc in the $\tau$-coordinate lies
on the imaginary axis. Since $\tau$ is locally conformal,
the exterior of the unit disc is mapped locally to one side
of this axis. Squaring maps that half-neighbourhood onto a
neighbourhood of $0$ with one radial slit removed. Under (3),
this slit is precisely the local antenna segment below
$a+iB$. Hence every sufficiently close point to $a+iB$
off the wall has a preimage in $|\zeta|>1$ near $\zeta_*$.

On the other hand, the local inverse theorem at $\zeta_0$
implies that a full neighbourhood of $w_0$ is contained in
the image of a neighbourhood of $\zeta_0$. Choose a point
$w$ in this neighbourhood, off the wall and sufficiently
close to $w_0$. The preceding square-coordinate description
gives a preimage of $w$ near $\zeta_*$, while the inverse
theorem gives a preimage near $\zeta_0$. These are distinct,
and $w\notin K$, contradicting $n(w)=1$ in (2).

We have proved that
$\phi(\{|\zeta|>1\})\cap K=\varnothing$.
Together with (2), this shows that every point of
$\mathbb C\setminus K$ has exactly one preimage in
$|\zeta|>1$. Thus $\phi$ is a conformal bijection from
$\{|\zeta|>1\}$ onto $\mathbb C\setminus K$.

Finally, the reflection identity
\[
       \phi(\overline{\zeta})=\overline{\phi(\zeta)}
\]
and injectivity imply that $\phi(\zeta)$ is nonreal whenever
$\zeta$ is nonreal: otherwise
$\phi(\zeta)=\phi(\overline\zeta)$, forcing
$\zeta=\overline\zeta$. The image under $\phi$ of
\[
       \{\zeta:|\zeta|>1,\ \Im\zeta>0\}
\]
is connected and does not meet the real axis. It therefore lies
entirely in one of the two open half-planes. Since
$\phi(\zeta)\sim r\zeta$ as $\zeta\to\infty$, this image
contains points in the upper half-plane, and hence lies wholly
in the upper half-plane. This proves the final assertion.
\end{proof}
\subsection{The Cauchy transform}
Define $G$ on $\C\setminus K$ by
$G(\phi(\zeta))=\frac{2a}{pq}+\frac{2r}qP(\zeta)$, and let
\[
 \widetilde C(z)=\begin{cases}
 (\bar z-\rho z)/(pq),&z\in V,\\
 G(z)-z/q,&z\in\C\setminus K.
\end{cases}
\]

\begin{lemma}\label{lem:cauchy}
For the measure $\mu$ of Theorem~\ref{thm:measure}(b) we have $g_a\ge0$ and
$\widetilde C=C_\mu$. Moreover $\mu$ is a probability measure and
\begin{equation}\label{eq:m1}
 \int z\,d\mu=m_1:=d_0+\frac{2pr^3\sn^3}{3\pi q}.
\end{equation}
\end{lemma}

\begin{proof}
\emph{Continuity across $\Gamma$.} On $\Gamma$, $G=2\Re z/(pq)$, and
$2\Re z/(pq)-z/q=(\bar z-\rho z)/(pq)$.

\emph{Jump on the wall.} On the wall, $G$ is real. Hence
$\Im\widetilde C=-\Im z/q$ on both sides, and only the real part jumps. Let
$J=\widetilde C(a+0+is)-\widetilde C(a-0+is)$. For $|s|<b$ the right side
corresponds to $\theta_1(|s|)$, and the left side lies in $V$, where
$\widetilde C=2a/(pq)-z/q$ on the wall. For $b<|s|<B$ the two sides
correspond to $\theta_1(|s|)$ and $\theta_2(|s|)$, by the orientation used in
Lemma~\ref{lem:map}. In both cases
\[
 J=\frac{2r}q\bigl[\cos\theta_1(|s|)-\cos\theta_2(|s|)\bigr]=2\pi g_a(s),
\]
and $g_a\ge0$ since $0\le\theta_1\le\theta_2\le\alpha<\pi$.

\emph{Behaviour at infinity.} By Lemma~\ref{lem:coef},
\[
 \widetilde C(\phi(\zeta))=\frac1q\Bigl(\frac{2a}p+2rP(\zeta)-\phi(\zeta)
 \Bigr)=\frac ur-\frac{d_2}q\,u^2+O(u^3),
\]
the constant term vanishing by the formula for $d_0$, and the coefficient of
$u$ being $(r-d_1)/q=1/r$. Since $1/\phi=u/r-d_0u^2/r^2+O(u^3)$, we obtain
$\widetilde C(z)=z^{-1}+m_1z^{-2}+O(z^{-3})$.

\emph{Identification.} $\widetilde C$ is bounded, and by Green's formula
\[
 \partial_{\bar z}\widetilde C=\frac{\ind_V\,dA}{pq}
 +\frac J2\,ds\Big|_{z=a+is}=\pi\mu .
\]
By \eqref{eq:dW}, $\widetilde C-C_\mu$ is entire and tends to $0$ at
infinity, so it vanishes. The coefficients of $z^{-1}$ and $z^{-2}$ are the
total mass and the first moment.
\end{proof}

\subsection{Euler--Lagrange conditions}

\begin{proof}[Proof of Theorem~\ref{thm:measure}(b)]
Let $W=W_\mu$. Since $C_\mu=\widetilde C$ is bounded, $W$ is Lipschitz. By
\eqref{eq:dW}, $\nabla W=0$ in $V$, and outside $K$,
$\partial_zW=2x/(pq)-G$, that is,
\begin{equation}\label{eq:gradW}
 \partial_xW=2\Bigl(\frac{2x}{pq}-\Re G\Bigr),\qquad\partial_yW=2\Im G .
\end{equation}
Since $G$ is real on the wall, $\partial_yW=0$ there. By continuity,
$W=\ell$ on $K$ for one constant $\ell$.

\emph{Vertical monotonicity.} By symmetry it suffices to consider $y>0$.
Outside $K$, Lemma~\ref{lem:map} gives $\zeta=\phi^{-1}(z)$ with
$\Im\zeta>0$, so
\[
 \partial_yW=\frac{4r}q\Im P(\zeta)
 =\frac{2r}q\,\Im\zeta\,\bigl(1-|\zeta|^{-2}\bigr)>0.
\]
Moving vertically down from a point of $\{\Re z\le a\}\setminus K$, one
reaches either $K$ or a real point $x<x_L=\phi(-1)$, the leftmost point of
$K$. So it remains to show that $W$ decreases on $(-\infty,x_L)$.

\emph{The real axis.} Here $x=\phi(\zeta)$ with $\zeta=-1/u$, $0<u<1$, and by
\eqref{eq:gradW} the sign of $\partial_xW$ is that of
$h(\zeta)=\phi(\zeta)-a-rpP(\zeta)$. Since $X(-1)=1$, we have $h(-1)=0$; so it
suffices to show $h'>0$ on $(-\infty,-1)$. By \eqref{eq:Xprime},
\[
 h'=rp\Bigl[P'(X-1)+\frac{\sn}{\pi\zeta}
 +\frac\eta{2\pi}\bigl(1+\zeta^{-2}\bigr)\Bigr].
\]
From \eqref{eq:Xseries},
$X(-1/u)=\frac{\pi-\alpha}\pi+\frac{2\beta}\pi$, where
$\beta=\arg(1+ue^{i\alpha})$. Hence $h'=\frac{rp}{2\pi}E(u)$ with
\begin{align*}
 E(u)&=(1-u^2)(2\beta-\alpha)-2\sn u+(\alpha+\delta)(1+u^2)\\
 &=\delta(1+u^2)+2M(u),\qquad M(u)=\alpha u^2+(1-u^2)\beta-\sn u .
\end{align*}
Now $M(0)=0$, and $\beta'(u)=\sn/|1+ue^{i\alpha}|^2$. With
$\gamma=\alpha-\beta\ge0$,
\[
 M'(u)=2u\Bigl(\gamma-\frac{\sn(u+\cs)}{|1+ue^{i\alpha}|^2}\Bigr)
 =2u(\gamma-\sin\gamma\cos\gamma)\ge0,
\]
because $e^{-i\alpha}+u=|1+ue^{i\alpha}|\,e^{-i\gamma}$. Hence $M\ge0$ and
$E>0$.

Thus $W\ge\ell$ on $\{\Re z\le a\}$ and $W=\ell$ on $\supp\mu$, and
Lemma~\ref{lem:suff} gives $\mu=\mu_a$.

\emph{Regularity of $g_a$.} Continuity and $g_a(\pm B)=0$ are clear, since
$\theta_1(B)=\theta_2(B)$. Let
$g_1(s)=\frac r{\pi q}\bigl(\cos\theta_1(s)-\cs\bigr)$, which is real-analytic
near $s=b$, because $y'(\theta_1(b))>0$. Then $g_a=g_1$ for $0\le s\le b$,
while $g_a<g_1$ for $b<s<B$, since $\theta_2<\alpha$ there. So $g_a$ is not
analytic at $b$; by symmetry the same holds at $-b$.
\end{proof}

\section{The rate function}\label{sec:ratefn}

\begin{proof}[Proof of Theorem~\ref{thm:rate}]
The limit is given by Theorem~\ref{thm:index}, and $\mathcal F=0$ for
$a\ge p$. For $a\le-a_*$,
$I(\mu_a)=\int Q\,d\mu_a+\mathcal E(\mu_a)$ with $\int s^2d\mu_a=q/2$ and
$\mathcal E(\mu_a)=\frac14-\log\frac{\sqrt{2q}}2$, which gives the formula.
Let now $-a_*<a<p$.

\emph{Step 1: a scaling identity.} The maps $z\mapsto a+t(z-a)$, $t>0$,
preserve the half-plane. If $\mu_{a,t}$ is the image of $\mu_a$, then
$\mathcal E(\mu_{a,t})=\mathcal E(\mu_a)-\log t$. Differentiating
$I(\mu_{a,t})$ at its minimum $t=1$ gives
$2\int Q\,d\mu_a-2am_1/p-1=0$, that is,
\begin{equation}\label{eq:vir}
 \int Q\,d\mu_a=\frac12+\frac{a\,m_1}p.
\end{equation}

\emph{Step 2: the constant $\ell$.} The function
$-2U^{\mu_a}(\phi(\zeta))+2\log|\zeta|$ is harmonic in $|\zeta|>1$, including
infinity, where it equals $-2\log r$, and it is continuous up to the circle.
There $-2U^{\mu_a}=\ell-Q$. By the mean value property,
\begin{equation}\label{eq:ellmean}
 \ell=-2\log r+\av{Q\circ\phi},
\end{equation}
where $\av{\cdot}$ is the average over the unit circle.

\emph{Step 3: the average of $Q$.} Write $x+iy=\phi(e^{i\theta})$. Since
$\av{x^2-y^2}=\av{\phi^2}$ is the constant Laurent coefficient of $\phi^2$,
and $1/p+1/q=2/(pq)$,
\[
 \av{Q\circ\phi}=\frac{2\av{x^2}}{pq}-\frac{\av{\phi^2}}q,\qquad
 \av{\phi^2}=d_0^2+2rd_1=d_0^2+2r^2-2q .
\]
By Lemma~\ref{lem:bdry}, $x=a-rp\,(\cs-\cos\theta)_+$. Put
\[
 I_1=\int_\alpha^\pi(\cs-\cos\theta)\,d\theta=(\pi-\alpha)\cs+\sn,
\]
\[
 I_2=\int_\alpha^\pi(\cs-\cos\theta)^2\,d\theta
 =\cs I_1+\tfrac12(\pi-\alpha+\sn\cs).
\]
Then $\av{x^2}=a^2-2arp\,I_1/\pi+r^2p^2I_2/\pi$. The constant term of
\eqref{eq:phi} shows that $rp\,I_1/\pi=a-d_0$, and \eqref{eq:ra} shows that
$p(\pi-\alpha+\sn\cs)=2\pi-\pi q/r^2$. Hence
\[
 \av{x^2}=-a^2+2ad_0+rp\,\cs\,(a-d_0)+r^2p-\frac{pq}2 .
\]
Inserting this,
\[
 \av{Q\circ\phi}=1+\frac1q\Bigl[\frac{4ad_0-2a^2}p+2r\cs(a-d_0)-d_0^2\Bigr].
\]
Since $2r\cs=2a/p-d_0$, the bracket equals $ad_0(2/p-1)=ad_0\,q/p$.
Therefore, by \eqref{eq:ellmean},
\[
 \ell=1-2\log r+\frac{a\,d_0}p .
\]

\emph{Step 4: conclusion.} Since $W=\ell$ on the support,
$\ell=\int Q\,d\mu_a-2\int U^{\mu_a}d\mu_a$, so
$I(\mu_a)=\frac12\bigl(\int Q\,d\mu_a+\ell\bigr)$. With \eqref{eq:vir},
\[
 \mathcal F(a)=-\log r+\frac{a\,(d_0+m_1)}{2p}.
\]
Now \eqref{eq:Fa} follows from \eqref{eq:m1} and the formula for $d_0$.
\end{proof}

\begin{proof}[Proof of Theorem~\ref{thm:trans}]
\emph{First derivative.} Translating $\mu_a$ by $h\in\R$ gives an admissible
measure for the wall at $a+h$, so
\[
 \mathcal F(a+h)\le\mathcal F(a)+\frac{2hm_1(a)+h^2}p .
\]
Apply the same inequality from $a+h$ with shift $-h$. Since $m_1$ is
continuous on $\R$ (with $m_1=0$ for $a\ge p$ and $m_1=a$ for $a\le-a_*$), we
get $\mathcal F'=2m_1/p$.

\emph{Second derivative.} By \eqref{eq:m1},
$m_1=\frac{2a}p-2r\cs+\frac{2p}{3\pi q}r^3\sn^3$. Using \eqref{eq:da},
\[
 \Bigl(\frac{2a}p\Bigr)'=-\frac{2r\sn(\eta^2-\sn^2)}{\delta(\eta-\sn\cs)},
 \qquad(-2r\cs)'=\frac{2r\sn\,\eta}{\eta-\sn\cs},
\]
\[
 \Bigl(\frac{2p}{3\pi q}r^3\sn^3\Bigr)'
 =\frac{2r\sn^2(\eta\cs-\sn)}{(\eta-\sn\cs)^2}.
\]
The sum of the last two terms is
$2r\sn(\eta^2-\sn^2)/(\eta-\sn\cs)^2$. Hence
\[
 m_1'=-\frac{2r\,\sn\,(\eta^2-\sn^2)(\alpha-\sn\cs)}
 {\delta\,(\eta-\sn\cs)^2}<0 .
\]
Dividing by $a'$ from \eqref{eq:da} gives the formula for
$\mathcal F''=2m_1'/(pa')$. In particular $m_1$ increases with $a$ and
vanishes at $a=p$, so $\mathcal F'<0$. The limits of $\mathcal F''$ at the
two ends are $0$ and $2/p$, which match the outer regimes, so
$\mathcal F\in C^2$.

\emph{Transition at $a=p$.} As $\alpha\to0$, \eqref{eq:da} gives
$a'\sim-p\alpha$, so $t:=p-a\sim p\alpha^2/2$. Since
$\alpha-\sn\cs\sim\frac23\alpha^3$,
\[
 \mathcal F''\sim\frac{8\alpha^3}{3p^2\delta}
 \sim\frac{8}{3p^2\delta}\Bigl(\frac2p\Bigr)^{3/2}t^{3/2}.
\]
Integrating twice from $t=0$ multiplies the constant by $4/35$ and gives the
first asymptotics.

\emph{Transition at $a=-a_*$.} As $\beta=\pi-\alpha\to0$ we have
$\eta\to2\pi/p$ and $r^2\to q/2$, so
$t:=a+a_*\sim p\beta^2/\sqrt{2q}$. Since
$\alpha-\sn\cs=\pi-\frac23\beta^3+O(\beta^5)$,
\[
 \frac2p-\mathcal F''\sim\frac{2q}{3\pi p}\,\beta^3
 \sim\frac{2q}{3\pi p}\Bigl(\frac{\sqrt{2q}}p\Bigr)^{3/2}t^{3/2}.
\]
Integrating twice gives the second asymptotics.
\end{proof}

\begin{proof}[Proof of Corollary~\ref{cor:centre}]
For $a=0$ the second equation in \eqref{eq:ra} reads $\eta\cs=\sn$, that is,
$\tan\alpha=\alpha+\delta$. Then $\eta-\sn\cs=\sn^3/\cs$, and
\eqref{eq:Fa} reduces to $-\log r$.
\end{proof}

\section{The real elliptic ensemble}\label{sec:real}

Let $G$ have independent real Gaussian entries of variance $1/N$,
$S=(G+G^{\mathsf T})/\sqrt2$, $A=(G-G^{\mathsf T})/\sqrt2$ and
$X^{\R}=\sqrt{p/2}\,S+\sqrt{q/2}\,A$. Let $\PbR_N$ be its law. If there are
$L$ real eigenvalues and $M$ pairs $z_j,\bar z_j$ with $\Im z_j>0$, $L+2M=N$,
the joint density on $\R^L\times\C_+^M$ is
$c_N\frac{2^M}{L!\,M!}\,w$, where $c_N$ does not depend on $L$ and
\[
 w=\prod_{1\le j<k\le N}|z_j-z_k|\prod_{\mathrm{real}}e^{-Nx^2/(2p)}
 \prod_{\mathrm{pairs}}e^{-N\Re(z^2)/p}\,
 \mathrm{erfc}\Bigl(\sqrt{\tfrac{2N}{pq}}\,\Im z\Bigr),
\]
see \cite{LS,FN}. The first product runs over all $N$ eigenvalues. Call
$\mu\in\mathcal P(\C)$ \emph{symmetric} if it is invariant under
$z\mapsto\bar z$.

\begin{theorem}\label{thm:realldp}
Under $\PbR_N$ the measures $\mu_N$ satisfy a large deviation principle at
speed $N^2$ with good rate function equal to $\frac12(I-\frac34)$ on
symmetric measures and $+\infty$ elsewhere.
\end{theorem}

\begin{proof}
Let $Z^{\R}_N(A)$ be the sum over $L$ of
$\frac{2^M}{L!M!}\int w\,\ind_A$.

\emph{Upper bound.} Let $F$ be closed, consisting of symmetric measures. Since
$\mathrm{erfc}(t)\le e^{-t^2}$ for $t\ge0$, each pair has weight at most
$e^{-NQ(z)}=e^{-N(Q(z)+Q(\bar z))/2}$. Hence $w\le e^{-\mathcal H_N/2}$, where
$\mathcal H_N$ is taken over all $N$ eigenvalues. As in
Lemma~\ref{lem:upper},
\[
 w\le\exp\Bigl\{-\frac{N^2}2J_M(\mu_N)+\frac{NM}2
 -\frac12\sum_{j=1}^NQ(z_j)\Bigr\}.
\]
The last factor is integrable on $\R^L\times\C_+^M$ with integral $e^{O(N)}$,
and the combinatorial factors contribute $e^{o(N^2)}$. So
$\limsup N^{-2}\log Z_N^{\R}(F)\le-\frac12\inf_FI$.

\emph{Approximation.} Let $\mu$ be symmetric, with compact support and finite
energy. Define $T(z,\sigma)=z+i\epsilon\sigma$, where
$\sigma=\mathrm{sign}\,\Im z$ if $\Im z\ne0$, and $\sigma=\pm1$ with
probability $\frac12$ each if $z$ is real. Let $\mu^\epsilon$ be the law of
$T$ when $z$ has law $\mu$. For independent copies,
$|T-T'|\ge|z-z'|$, so $\mathcal E(\mu^\epsilon)\le\mathcal E(\mu)$.
Convolving with the uniform measure on the disc of radius $\epsilon/2$ and
using Lemma~\ref{lem:reg}, we get symmetric measures $\nu_\epsilon\to\mu$ with
bounded density, supported in $\{|\Im z|\ge\epsilon/2\}$, and
$\limsup I(\nu_\epsilon)\le I(\mu)$.

\emph{Lower bound.} Let $\nu=\nu_\epsilon$. Take $M=\lfloor N/2\rfloor$, let
$z_1,\dots,z_M$ be independent with law $2\nu|_{\C_+}$, and if $N$ is odd add
one real point, uniform on an interval of length one. For $t\ge0$ one has
$\mathrm{erfc}(t)\ge c\,e^{-t^2}/(1+t)$, and here $t=O(\sqrt N)$. Hence
$w\ge e^{-\mathcal H_N/2-CN\log N}$. Moreover
$\E\,\mathcal H_N=N^2I(\nu)+O(N)$, since the terms $\log|z_j-\bar z_j|$ are
bounded on the support. Jensen's inequality, as in Lemma~\ref{lem:sample}, gives
$\liminf N^{-2}\log Z_N^{\R}(A_N)\ge-\frac12I(\nu)$ for events $A_N$
whose probability under the sampling tends to $1$. The law of large numbers
and the upper bound now give the principle, with
$N^{-2}\log Z_N^{\R}\to-\frac38$. The factor $c_N$ cancels in probabilities.
\end{proof}

\begin{theorem}\label{thm:realwall}
For all $a\in\R$ and $0\le c<\frac12$,
\begin{align*}
 \lim_{N\to\infty}\frac1{N^2}\log\PbR_N(\max_j\Re z_j\le a)
 &=-\tfrac12\mathcal F(a),\\
 \lim_{N\to\infty}\frac1{N^2}\log\PbR_N(\#\{j:\Re z_j>0\}\le cN)
 &=-\tfrac12\bigl(I(\mu_{\rho,c})-\tfrac34\bigr),
\end{align*}
and, conditionally on these events, $\mu_N$ concentrates on $\mu_a$,
respectively $\mu_{\rho,c}$.
\end{theorem}

\begin{proof}
The minimisers are unique and the constraints and $I$ are invariant under
conjugation, so $\mu_a$ and $\mu_{\rho,c}$ are symmetric. The upper bounds and
the concentration follow from Theorem~\ref{thm:realldp}. For the lower bounds,
translate and mix as in the proof of Theorem~\ref{thm:index}, using the
symmetric discs $\{|z+2\mp i|<\frac12\}$ for $\nu_0$, then apply the
approximation and the sampling above. The extra real point is placed in
$[a-2,a-1]$, respectively $[-2,-1]$.
\end{proof}

At $\rho=0$ and $\rho\to1$ the normalisation agrees with real Ginibre and GOE
matrices. In particular $\frac12\mathcal F(0)\to\frac14\log3$ as $\rho\to1$,
the Dean--Majumdar value for GOE. For $0\le\rho<1$,
Theorems~\ref{thm:rate} and~\ref{thm:realwall} give explicitly the rate
function for the rightmost eigenvalue which appears in \cite{BFK}.

\section{The crossover to one dimension}\label{sec:cross}

For a probability measure $\mu$ on $\R$ let
\[
 I_1(\mu)=\iint\Bigl[\frac{x^2+x'^2}4-\log|x-x'|\Bigr]d\mu(x)\,d\mu(x'),
\]
and $I_1=+\infty$ if $\mu$ is not supported on $\R$. Then $\min I_1=\frac34$.
Let $\mathcal F_1(a)=\inf\{I_1(\mu):\supp\mu\subset(-\infty,a]\}-\frac34$.

\begin{theorem}\label{thm:crossldp}
Let $\rho_N\to1$, $\rho_N<1$. Under $\Pb_N$ with $\rho=\rho_N$, the measures
$\mu_N$ satisfy a large deviation principle at speed $N^2$ with rate
$I_1-\frac34$. Under $\PbR_N$ the same holds with rate
$\frac12(I_1-\frac34)$.
\end{theorem}

\begin{proof}
Write $q=q_N$ and $\widetilde Z_N(A)=q^{-N/2}Z_N(A)$; the prefactor cancels in
probabilities.

\emph{Upper bound.} For $q\le q_0$ one has $Q\ge Q_0:=x^2/2+y^2/q_0$, and
$\int e^{-Q}dA=\pi\sqrt{pq}$. Let $I^{(q_0)}$ and $J_M^{(q_0)}$ be the
functionals built with $Q_0$. The proof of Lemma~\ref{lem:upper} gives
\[
 \widetilde Z_N(F)\le(\pi\sqrt p)^N
 \exp\bigl(-N^2\inf_FJ_M^{(q_0)}+NM\bigr).
\]
Hence $\limsup N^{-2}\log\widetilde Z_N(F)\le-\inf_FI^{(q_0)}$. Now
$I^{(q_0)}$ increases as $q_0\downarrow0$ and has compact sublevel sets. If
$\mu$ is a limit point of minimisers on $F$ with bounded values, then
$I^{(q_1)}(\mu)$ is bounded for all $q_1$, so $\mu$ is supported on $\R$.
Therefore $\lim_{q_0\to0}\inf_FI^{(q_0)}\ge\inf_FI_1$.

\emph{Lower bound.} Substitute $z_j=x_j+i\sqrt{q/N}\,t_j$ with
$t_j\in[-1,1]$. The Jacobian is $(q/N)^{N/2}$, $Ny_j^2/q=t_j^2\le1$, and
$|z_j-z_k|\ge|x_j-x_k|$. Hence, if $A_N$ contains all such configurations
with $x\in A'_N$,
\[
 \widetilde Z_N(A_N)\ge e^{-CN\log N}\int_{A'_N}
 \exp\Bigl\{-\frac Np\sum_jx_j^2+\sum_{j\ne k}\log|x_j-x_k|\Bigr\}dx .
\]
Let $\mu$ be supported on a compact subset of $\R$ with finite energy, and
$\nu$ its convolution with the uniform law on $[-\epsilon,\epsilon]$. By the
Fourier representation of the logarithmic energy,
$\mathcal E(\nu)\le\mathcal E(\mu)$. Sampling the $x_j$ independently from
$\nu$ and using Jensen's inequality as in Lemma~\ref{lem:sample}, together
with $p\to2$, gives the lower bound $-I_1(\nu)$.

\emph{Real matrices.} The upper bound follows from
$w\le e^{-\mathcal H_N/2}$ and $\mathcal H_N\ge\sum_{j\ne k}f_0(z_j,z_k)
+\sum_jQ(z_j)$, where $f_0$ is built with $Q_0$; all integrals are bounded
uniformly in $q$. For the lower bound keep only the sector $L=N$, which is the
integral above with exponent halved. No prefactor is needed.
\end{proof}

\begin{corollary}
For every $\rho_N\to1$ and $a\in\R$,
$N^{-2}\log\Pb_N(\max_j\Re z_j\le a)\to-\mathcal F_1(a)$, and for real matrices
the limit is $-\frac12\mathcal F_1(a)$.
\end{corollary}

\begin{proof}
The upper bound is immediate. For the lower bound, translate a minimiser for
$\mathcal F_1(a)$ by $-2\epsilon$ and convolve as above; $t_j$ does not affect
the real parts.
\end{proof}

\begin{theorem}\label{thm:conv}
Put $r_1(a)=\min\{1,(a+\sqrt{a^2+12})/6\}$. As $\rho\to1$,
$\mathcal F\to\mathcal F_1$ in $C^2$ on $[-M,\infty)$ for every $M$, and
\[
 \mathcal F_1(a)=\int_a^2(t-a)\bigl(1-r_1(t)^2\bigr)dt\quad(a<2).
\]
\end{theorem}

\begin{proof}
Let $g=\alpha-\sin\alpha\cos\alpha$. By \eqref{eq:ra},
$r^2=\delta/(g+\delta)$, so Theorem~\ref{thm:trans} reads
$\mathcal F''=\frac4{p^2}(1-r^2)$. Let $r$ vary in $[r_0,1)$. Then
$g=\delta(r^{-2}-1)\to0$, so $\alpha\to0$ uniformly, and
$\alpha\cos\alpha-\sin\alpha=-\frac g2(1+O(\alpha^2))$. Hence
\[
 a=rp\Bigl[\cos\alpha+\frac{\alpha\cos\alpha-\sin\alpha}\delta\Bigr]
 \longrightarrow3r-\frac1r .
\]
Since $a$ is increasing in $r$, the inverse functions converge, and by
monotonicity $\mathcal F''\to1-r_1^2$ uniformly on $[-M,\infty)$. As
$\mathcal F$ and $\mathcal F'$ vanish for $a\ge2$, this gives $C^2$
convergence to the integral above. It equals $\mathcal F_1$: otherwise, along
some $\rho_N\to1$ converging slowly enough, Theorem~\ref{thm:rate} would
contradict the corollary above.
\end{proof}

\begin{theorem}\label{thm:window}
Let $s=\lambda^2+\frac43\lambda^3$ with $\lambda\ge0$. Locally uniformly in
$s\ge0$, as $\rho\to1$,
\[
 \delta^{-6}\,\mathcal F(p-\delta^2s)\longrightarrow\Psi(s)
 =\frac8{105}\lambda^7+\frac{11}{45}\lambda^8+\frac{16}{81}\lambda^9 .
\]
\end{theorem}

\begin{proof}
Put $\alpha=\delta\lambda$, with $\lambda$ bounded. Then $r=1+O(\delta^2)$,
$\eta-\sn\cs=\delta(1+O(\delta^2))$ and
$\eta^2-\sn^2=\delta^2(1+2\lambda+O(\delta^2))$. By \eqref{eq:da},
$da/d\lambda=-p\delta^2\lambda(1+2\lambda)(1+O(\delta^2))$, so that
$(p-a)/\delta^2\to s$, since $p\to2$. By Theorem~\ref{thm:trans},
$\delta^{-2}\mathcal F''(a)\to\frac23\lambda^3$. Thus
$h(s)=\delta^{-6}\mathcal F(p-\delta^2s)$ satisfies $h(0)=h'(0)=0$ and
$h''\to\frac23\lambda(s)^3$. Integrating twice with
$ds=2\lambda(1+2\lambda)\,d\lambda$ gives the formula.
\end{proof}

As $s\to0$, $\Psi\sim\frac8{105}s^{7/2}$, in agreement with
Theorem~\ref{thm:trans}. As $s\to\infty$, $\Psi\sim s^3/12$, which is the
third order behaviour of $\mathcal F_1$ at $a=2$. At fixed $a<2$ one has
$\alpha\asymp q^{1/3}$, so that the points $b$ and $B$ of
Theorem~\ref{thm:measure} are of order $q^{2/3}$.

\section{Rank-one perturbation}\label{sec:rankone}

Let $u$ be a deterministic unit vector, $\theta\in\C$, and $\Pb^\theta_N$ the
law of $M=X+\theta uu^*$ and of its eigenvalues. Put
\[
 b_\theta=\bar\theta-\rho\theta,\qquad
 Q(\theta)=\frac{|\theta|^2-\rho\Re\theta^2}{pq}.
\]
Shifting the mean in the Gaussian density of $X$ gives
\begin{equation}\label{eq:LR}
 \frac{d\Pb^\theta_N}{d\Pb_N}(M)=\exp\Bigl\{N\Bigl[
 \frac{2\Re(b_\theta\,u^*Mu)}{pq}-Q(\theta)\Bigr]\Bigr\}=:\Lambda_\theta(M).
\end{equation}

\subsection{The leading order}

\begin{theorem}\label{thm:stable}
Let $\theta=\theta_N=o(\sqrt N)$. Then Theorems~\ref{thm:ldp} and
\ref{thm:index} hold with $\Pb^\theta_N$ in place of $\Pb_N$.
\end{theorem}

\begin{proof}
Under $\Pb_N$ the variable $2N\Re(b_\theta u^*Xu)/(pq)$ is a centred real
Gaussian with variance $2NQ(\theta)$. Hence for $k>1$,
\[
 \E_{\Pb_N}[\Lambda_\theta^k]=\E_{\Pb^\theta_N}[\Lambda_\theta^{-k}]
 =e^{k(k-1)NQ(\theta)} .
\]
Let $1/k+1/k'=1$. By H\"older's inequality, for every event $A$,
\[
 \Pb^\theta_N(A)\le e^{(k-1)NQ(\theta)}\Pb_N(A)^{1/k'},\qquad
 \Pb_N(A)\le e^{(k-1)NQ(\theta)}\Pb^\theta_N(A)^{1/k'} .
\]
Here $NQ(\theta_N)=o(N^2)$. Take logarithms, divide by $N^2$, let
$N\to\infty$ and then $k'\to1$.
\end{proof}

The same holds for $X+A_N$ with deterministic $A_N$ such that
$\operatorname{tr}A_NA_N^*=o(N)$.

\subsection{An exact formula}
Let $\E_w$ be expectation over the uniform law on the simplex
$\Delta_N=\{w\in[0,1]^N:\sum w_j=1\}$.

\begin{proposition}\label{prop:exact}
$d\Pb^\theta_N/d\Pb_N(z_1,\dots,z_N)=L_N(z)$, where
\[
 L_N(z)=e^{-NQ(\theta)}\,\E_w\exp\Bigl\{\frac N{pq}\Bigl[
 2\Re\Bigl(b_\theta\sum_jw_jz_j\Bigr)
 +\frac{|b_\theta|^2}2\Bigl(1-\sum_jw_j^2\Bigr)\Bigr]\Bigr\}.
\]
\end{proposition}

\begin{proof}
Use the Schur decomposition $M=U(D+T)U^*$, with $D$ diagonal and $T$ strictly
upper triangular. Under $\Pb_N$, the eigenvalues, $U$ and $T$ are
independent, $U$ is Haar distributed, and the $T_{jk}$ are independent centred
complex Gaussians with $\E|T_{jk}|^2=pq/N$. With $v=U^*u$,
\[
 u^*Mu=\sum_j|v_j|^2z_j+\sum_{j<k}\bar v_jT_{jk}v_k .
\]
Average \eqref{eq:LR} over $T$, using
$\E e^{2\Re(\tau T_{jk})}=e^{|\tau|^2pq/N}$ for $\tau\in\C$. Finally,
$w_j=|v_j|^2$ is uniform on $\Delta_N$, and
$\sum_{j<k}w_jw_k=\frac12\bigl(1-\sum_jw_j^2\bigr)$.
\end{proof}

\subsection{The correction of order $N$}
Let $\theta\ge0$ be fixed, $F_N=\{\Re z_j\le0\text{ for all }j\}$,
$\mu=\mu_0$, $m_w=\mu(i\R)$ and $\kappa=2\theta/p$. By
Theorem~\ref{thm:measure}, $m_w>0$. Hence the decreasing function
$\lambda\mapsto\int d\mu/(\lambda-\kappa x)$, $x=\Re z$, goes from $+\infty$
on $(0,1]$ to a value at most $1$, and there is a unique
$\lambda\in(0,1]$ with
\begin{equation}\label{eq:lambda}
 \int\frac{d\mu(z)}{\lambda-\kappa x}=1 .
\end{equation}

\begin{theorem}\label{thm:wall}
For every $\rho\in(-1,1)$ and $\theta\ge0$,
\[
 \lim_{N\to\infty}\frac1N\log\frac{\Pb^\theta_N(F_N)}{\Pb_N(F_N)}
 =\Phi(\theta):=\lambda-1-\frac{\theta^2}2
 -\int\log(\lambda-\kappa x)\,d\mu(z).
\]
\end{theorem}

\begin{proof}
The ratio equals $\E_{\Pb_N}[L_N\mid F_N]$. On $F_N$ set $t_j=\kappa x_j\le0$
and $\mathsf r_j=\lambda-t_j\ge\lambda$. Since $b_\theta=q\theta$,
\[
 L_N=e^{-N\theta^2/2}\,\E_w\exp\Bigl\{N\Bigl[Y-\frac\tau2\sum_jw_j^2
 \Bigr]\Bigr\},\qquad Y=\sum_jw_jt_j,\quad\tau=\frac{q\,\theta^2}p .
\]
Let $\mathbb Q$ be the law of $w_j=E_j/\sum_kE_k$, where the $E_j$ are
independent exponential variables of rate $\mathsf r_j$. Integrating out
$\sum_kE_k$ shows that its density with respect to the uniform law on
$\Delta_N$ is $\prod_j\mathsf r_j\,(\lambda-Y)^{-N}$. Hence, for bounded
measurable $h$,
\begin{equation}\label{eq:tilt}
 \E_w\bigl[e^{NY}h(w)\bigr]=\Bigl(\prod_j\mathsf r_j\Bigr)^{-1}
 \E_{\mathbb Q}\bigl[e^{N(Y+\log(\lambda-Y))}h(w)\bigr].
\end{equation}

\emph{Upper bound.} Since $y+\log(\lambda-y)\le\lambda-1$ for $y<\lambda$,
and $\tau\ge0$,
\begin{equation}\label{eq:Lup}
 L_N\le\exp\Bigl\{N\Bigl[\lambda-1-\frac{\theta^2}2
 -\frac1N\sum_j\log\mathsf r_j\Bigr]\Bigr\}
 \le e^{N(\lambda-1-\theta^2/2-\log\lambda)} .
\end{equation}

\emph{Typical configurations.} Fix $\epsilon>0$ and let $G_N\subset F_N$ be
the set where
\[
 \Bigl|\frac1N\sum_j\frac1{\mathsf r_j}-1\Bigr|<\epsilon,\qquad
 \Bigl|\frac1N\sum_j\log\mathsf r_j-\int\log(\lambda-\kappa x)\,d\mu\Bigr|
 <\epsilon .
\]
We claim that $\Pb_N(G_N^c\mid F_N)\le e^{-\sigma N^2}$ for some $\sigma>0$
and all large $N$. First,
$\sum|z_j|^2\le\operatorname{tr}XX^*
=\frac p2\operatorname{tr}H^2+\frac q2\operatorname{tr}K^2
\le\operatorname{tr}H^2+\operatorname{tr}K^2$, and
$\E e^{N\operatorname{tr}H^2/4}=2^{N^2/2}$. So for $R$ large,
$\Pb_N(\sum|z_j|^2>RN)/\Pb_N(F_N)$ is exponentially small in $N^2$, using
Theorem~\ref{thm:index}. Second, on the set $\sum|z_j|^2\le RN$ the function
$\log(\lambda+\kappa|x|)$ is uniformly integrable with respect to $\mu_N$,
while $1/(\lambda+\kappa|x|)$ is bounded and continuous. The claim therefore
follows from the concentration statement in Theorem~\ref{thm:index}.

\emph{Conclusion of the upper bound.} Split the expectation over $G_N$ and its
complement and use \eqref{eq:Lup}:
\[
 \E[L_N\mid F_N]\le
 e^{N(\lambda-1-\theta^2/2-\int\log(\lambda-\kappa x)\,d\mu+\epsilon)}
 +e^{CN-\sigma N^2}.
\]

\emph{Lower bound.} Take a configuration in $G_N$. Under $\mathbb Q$ the
$E_j$ have means $1/\mathsf r_j\le1/\lambda$, and
$|t_j|/\mathsf r_j\le1$. By Chebyshev's inequality, uniformly over $G_N$, with
$\mathbb Q$-probability tending to $1$,
\[
 \frac1N\sum_jE_j=\frac1N\sum_j\frac1{\mathsf r_j}+o(1),\qquad
 \frac1N\sum_jt_jE_j=\frac\lambda N\sum_j\frac1{\mathsf r_j}-1+o(1).
\]
Also $\sum_jw_j^2=\sum E_j^2/(\sum E_j)^2\to0$ in probability. Hence
$Y=\lambda-1+O(\epsilon)+o(1)$. Restricting \eqref{eq:tilt} to this event and
using the definition of $G_N$ gives
\[
 L_N\ge\exp\Bigl\{N\Bigl[\lambda-1-\frac{\theta^2}2
 -\int\log(\lambda-\kappa x)\,d\mu-o_\epsilon(1)\Bigr]\Bigr\}
\]
for large $N$, where $o_\epsilon(1)\to0$ as $\epsilon\to0$. Multiply by
$\Pb_N(G_N\mid F_N)\to1$ and let $\epsilon\to0$.
\end{proof}

\begin{corollary}\label{cor:Phi}
$\Phi(0)=0$, $\Phi'(\theta)=-\theta-(1-\lambda)/\theta$ for $\theta>0$, and
$\Phi(\theta)\le-\theta^2/2$. As $\theta\to\infty$, $\lambda\to m_w$ and
$\Phi(\theta)=-\theta^2/2-(1-m_w)\log\theta+O(1)$.
\end{corollary}

\begin{proof}
For $\theta=0$, $\lambda=1$. The derivative of $\Phi$ in $\lambda$ vanishes by
\eqref{eq:lambda}, so
$\Phi'(\theta)=-\theta+\frac2p\int\frac{x\,d\mu}{\lambda-\kappa x}$, and
$\int\frac{\kappa x\,d\mu}{\lambda-\kappa x}=\lambda-1$. This gives the
formula and the inequality. By \eqref{eq:lambda}, $\lambda\ge m_w$. By
dominated convergence the part of the integral in \eqref{eq:lambda} from
$x<0$ tends to $0$; hence $\lambda\to m_w$. The expansion follows, since
$\int_{\{x<0\}}\log(\lambda-\kappa x)\,d\mu=(1-m_w)\log\kappa+O(1)$.
\end{proof}

\begin{remark}
There is no transition for $\theta\ge0$, because the wall carries mass. On
the unconstrained ellipse, by contrast, $\kappa x$ has a semicircle law of
variance $\theta^2$; the analogous equation gives $\lambda=1+\theta^2$ and
$\Phi=0$ for $\theta\le1$, and it has no solution for $\theta>1$, where an
outlier appears.
\end{remark}

\section{Open questions}

\begin{enumerate}
\item Walls in an arbitrary direction, $\Re(e^{-i\varphi}z)\le a$. For
$\rho\ne0$ these do not reduce to the present case.
\item Explicit formulas for $\mu_{\rho,c}$ with $0<c<\frac12$. The exterior of
the support is then expected to be doubly connected.
\item Terms of lower order in $N$, for complex and real matrices.
\item A joint limit in the window of Theorem~\ref{thm:window} with $N$ finite.
\end{enumerate}




\end{document}